\documentclass[11pt]{article}
\usepackage{graphicx}
\usepackage{amsmath,amssymb,amsthm,amsfonts}
\usepackage[noadjust]{cite}
\usepackage{xcolor}
\usepackage{subfig}
\usepackage[hidelinks]{hyperref}
\hypersetup{pdftitle={Existence of Infinitely Many Nonradial Solutions for the Scalar Field Equation in Dimension Five}}
\allowdisplaybreaks[4]
\newtheorem{thm}{Theorem}[section]

\newtheorem{lem}[thm]{Lemma}
\newtheorem{prop}[thm]{Proposition}

\theoremstyle{definition}

\newtheorem{thmletter}{Theorem}

\theoremstyle{remark}
\newtheorem{rem}{Remark}[section]

\numberwithin{equation}{section}
\makeatletter
\renewenvironment{proof}[1][\proofname]{\par
  \pushQED{\qed}%
  \normalfont\topsep6\p@\@plus6\p@\relax
  \trivlist
  \item[\hskip\labelsep\normalfont\bfseries #1\@addpunct{.}]\ignorespaces
}{%
  \popQED\endtrivlist\@endpefalse
}
\makeatother
\newcommand{\R}{\mathbb R}

\newcommand{\norm}[1]{\left\lVert#1\right\rVert}

\DeclareMathOperator{\tr}{tr}
\DeclareMathOperator{\supp}{supp}
\DeclareMathOperator{\sgn}{sgn}
\DeclareMathOperator{\SO}{SO}
\DeclareMathOperator{\Sym}{Sym}
\newcommand{\dd}{\,d}

\begin{document}
\title{Existence of Infinitely Many Nonradial Solutions for $-\Delta u=g(u)$ in $\R^5$}
\author{Wei Ji\thanks{School of Mathematics and Statistics, and  Key Laboratory of Nonlinear Analysis $\&$ Applications (Ministry of Education), Central China Normal University, P.O. Box 71010, Wuhan 430079, P. R. China. Email: \texttt{jiwei2020@amss.ac.cn}. }
,\, 	Yong Luo\thanks{School of Mathematics and Statistics,  and  Hubei Key Laboratory of
Mathematical Sciences, Central China Normal University, P.O. Box 71010, Wuhan 430079, P. R. China. Email: \texttt{yluo@ccnu.edu.cn}.
Y. Luo is partially supported by NSF of China (Grant 12571119).}
}
\date{ }
\smallbreak\maketitle

\begin{abstract}
We study the existence of infinitely many nonradial solutions
for the scalar field equation $-\Delta u=g(u)$ in $\R^5$
under the Berestycki--Lions conditions.
By constructing a suitable closed subspace of $H^1(\R^5)$
and applying Ikoma's symmetric mountain pass theorem,
we obtain a sequence of nonradial sign-changing solutions $u_j$,
distinct up to translation, rotation and reflection, and their energies
tend to $+\infty$ as $j\to+\infty$.
This gives a positive answer in dimension five to the open question
of [H.~Berestycki and P.-L.~Lions, ARMA, 1983] on the existence
and multiplicity of nonradial solutions, completing the result
on infinite multiplicity for $N\ge4$.
\end{abstract}

infinitely many solutions
\vskip 0.2truein

\section{Introduction}\label{sec-introduction}

In this paper, we study nonradial solutions of the following
scalar field equation
\begin{equation}\label{mainequation}
 -\Delta u=g(u)\,\ \ \text{in}\ \ \R^N,
 \ \ u\in H^1(\R^N),
\end{equation}
where $N\ge3$ and $g:\R\to\R$ is continuous and odd. As in
\cite{BerestyckiLions1983I,BerestyckiLions1983II},
the nonlinearity $g$ is assumed to satisfy
the following Berestycki--Lions conditions:
\begin{enumerate}
\renewcommand{\theenumi}{\ensuremath{g_{\arabic{enumi}}}}
\renewcommand{\labelenumi}{(\theenumi)}
\item\label{eq-bl-origin}
$\displaystyle
 -\infty<\liminf_{s\to0}\frac{g(s)}s
 \le\limsup_{s\to0}\frac{g(s)}s<0,
$
\item\label{eq-bl-growth}
$\displaystyle
 \limsup_{s\to+\infty}\frac{g(s)}{s^{2^*-1}}\le0,
$
\item\label{eq-bl-positive}
$\displaystyle
 G(\xi)>0\ \ \text{for some}\ \ \xi>0,
 \ \ G(s):=\int_0^s g(t)\dd t\ \ \text{for any}\ \ s\in\R, 
$
\end{enumerate}
where $2^*=2N/(N-2)$. Our main result concerns the case
$N=5$.

Equation \eqref{mainequation} arises in the study of standing waves
for nonlinear Schr\"odinger and Klein--Gordon equations
\cite{Strauss1977,MussoPacardWei2012}.
Under \eqref{eq-bl-origin}--\eqref{eq-bl-positive},
Berestycki and Lions proved that, for $N\ge3$,
equation \eqref{mainequation} admits a positive
radial solution \cite{BerestyckiLions1983I}
and infinitely many distinct radial solutions
\cite{BerestyckiLions1983II}.
Under the additional assumption that
$|g(s)|/s^{2^*-1}\to0$ as $s\to+\infty$,
Jeanjean and Tanaka \cite{JeanjeanTanaka2003} proved that the
ground state energy of \eqref{mainequation} is a mountain pass value.
The existence of infinitely many radial solutions
for \eqref{mainequation} was further analyzed in 
\cite{HirataIkomaTanaka2010,JeanjeanLu2020,LiuKangTang2024} and the references therein. 

Berestycki and Lions \cite[Section~10.8]{BerestyckiLions1983II}
also pointed out that the existence of nonradial solutions of
\eqref{mainequation} and the number of such solutions up to rotations
remained open questions.
Under additional growth assumptions on $g$, Bartsch and Willem
\cite{BartschWillem1993} obtained infinitely many nonradial solutions
of \eqref{mainequation} for $N=4$ or $N\ge6$.
In these dimensions, Mederski \cite{Mederski2020}
proved the existence of infinitely many nonradial sign-changing
solutions of \eqref{mainequation} under
\eqref{eq-bl-origin}--\eqref{eq-bl-positive}.
Jeanjean and Lu \cite{JeanjeanLu2020} also obtained
a sequence $(w_j)$ of such solutions with energies tending to
$+\infty$ as $j\to+\infty$.
{Mederski \cite{Mederski2021} further studied
\eqref{mainequation} with zero or infinite mass
in $\mathcal D^{1,2}(\R^N)$,
and proved the existence of a nonradial solution for $N\ge4$
and infinitely many nonradial solutions for $N=4$ or $N\ge6$.}
The existence and properties of nonradial solutions of
\eqref{mainequation}, including the case $N=2$, were further
studied in
\cite{AoMussoPacardWei2016,AoMussoWei2019,ClappSoares2023,
LuLiu2026,Marzantowicz2019,ZhuYang2026}
and the references therein.

For $N=4$ or $N\ge6$, the multiplicity results in
\cite{BartschWillem1993,Mederski2020,JeanjeanLu2020}
were established using the following symmetry space.
Choose an integer $2\le m\le N/2$ satisfying
$N-2m\ne1$. We consider the group
\begin{equation}\label{groupG}
 \mathcal G:=O(m)\times O(m)\times O(N-2m)
\end{equation}
acting on $H^1(\R^N)$ by $(hu)(x):=u(h^{-1}x)$. Denote by
$H^1_{\mathcal G}(\R^N)$ the subspace of $\mathcal G$-invariant
functions. On $\R^N=\R^m\oplus\R^m\oplus\R^{N-2m}$, define
\[
 \sigma(x_1,x_2,x_3):=(x_2,x_1,x_3).
\]
The group $\{\operatorname{id},\sigma\}$ acts on
$H^1_{\mathcal G}(\R^N)$ by $\operatorname{id}u=u$ and
$(\sigma u)(x)=-u(\sigma x)$, so that its fixed point space is
given by
\[
 Y:=\bigl\{u\in H^1_{\mathcal G}(\R^N):\,u(\sigma x)=-u(x)
 \,\ \ \text{a.e. in}\ \ \R^N\bigr\}.
\]
The only radial function in $Y$ is zero, and the embedding
$Y\hookrightarrow L^p(\R^N)$ is compact for any $p\in(2,2^*)$.
Under suitable growth assumptions on $g$, one can use variational
methods to prove that \eqref{mainequation} has infinitely many
nonradial solutions in $Y$ when $N=4$ or $N\geq 6$ (see, for example, \cite{BartschWillem1993}
and \cite[Section~3.4]{Willem1996}).

If one nevertheless uses the same block decomposition in $N=5$
with $m=2$, then $N-2m=1$ and
$\mathcal G=O(2)\times O(2)\times O(1)$.
The last factor only imposes evenness in the last variable,
allowing symmetric pairs of bumps to escape to infinity
along that coordinate while remaining in $Y$.
This yields sequences bounded in $H^1(\R^5)$ that converge
weakly to zero but have nonvanishing $L^p$ norms.
Consequently, the embedding $Y\hookrightarrow L^p(\R^5)$
is not compact for $2<p<2^*$.
To overcome this lack of compactness, Lorca and Ubilla
\cite{LorcaUbilla2004} used a concentration-compactness argument
to obtain a nonradial sign-changing solution of a Schr\"odinger
equation with a positive potential and a superlinear nonlinearity.
For $N\geq 3$ and $g(s)=-s+|s|^{p-1}s$ with $1<p<\frac{N+2}{N-2}$, Musso, Pacard and Wei
\cite{MussoPacardWei2012} used  Lyapunov--Schmidt
reduction methods, based on the nondegeneracy of the positive radial ground
state, to construct infinitely many nonradial sign-changing solutions
of \eqref{mainequation}.
However, it remained open whether \eqref{mainequation}
admits infinitely many nonradial solutions in $\R^5$
under the general Berestycki--Lions assumptions
\eqref{eq-bl-origin}--\eqref{eq-bl-positive}.
The purpose of this paper is to give an affirmative answer
to this question.

Recall that a function
$u\in H^1(\R^5)$ is a weak solution of \eqref{mainequation}
if $g(u)\in L^1_{\mathrm{loc}}(\R^5)$ and
\[
 \int_{\R^5}\nabla u\cdot\nabla\varphi\dd x
 =\int_{\R^5}g(u)\varphi\dd x,
 \ \ \forall\,\varphi\in C_c^\infty(\R^5).
\]
Define the energy $J(u)$ for any $u\in H^1(\R^5)$ such that
$G(u)\in L^1(\R^5)$ by
\begin{equation}\label{eq-original-energy}
 J(u):=\frac12\int_{\R^5}|\nabla u|^2\dd x
 -\int_{\R^5}G(u)\dd x.
\end{equation}
We call a function nonradial if it is not radially symmetric
about any point of $\R^5$. Moreover, two weak solutions $u$ and $v$ of \eqref{mainequation}
are geometrically equivalent if there exist $a\in\R^5$,
$Q\in O(5)$ and $\epsilon\in\{-1,1\}$ such that
\begin{equation}\label{eq-geometric-equivalence}
 v(x)=\epsilon u(Qx+a)
 \,\ \ \text{a.e. in}\ \ \R^5.
\end{equation}
Our main result is the following existence theorem.

\begin{thm}\label{thm-main}
Suppose $N=5$ and $g\in C(\R)$ is odd and satisfies
\eqref{eq-bl-origin}--\eqref{eq-bl-positive}.
Then equation \eqref{mainequation} admits a sequence 
of pairwise geometrically inequivalent nonradial sign-changing
weak solutions $(u_j)_{j\ge1}$ satisfying
\begin{equation}\label{eq-main-oddness}
 u_j(-x)=-u_j(x)
 \,\ \ \text{for a.e.}\ \ x\in\R^5.
\end{equation}
Moreover, $G(u_j)\in L^1(\R^5)$ for each $j\ge1$ and
\begin{equation}\label{eq-main-energy-limit}
 0<J(u_j)<J(u_{j+1}),
 \ \ J(u_j)\to+\infty
 \ \ \text{as}\ \ j\to+\infty.
\end{equation}
\end{thm}

\begin{rem}
Although \cite[Theorem~3.11]{BiliottiSiciliano2021}
asserts the existence, under its hypotheses, of an unbounded sequence of
nonradial solutions also for $N=5$, the signed fixed-point
space used in its five-dimensional argument is trivial.
Indeed, $\SO(3)$-invariance in $y\in\R^3$ implies
$u(-y,z)=u(y,z)$, whereas the imposed antisymmetry
requires $u(-y,z)=-u(y,z)$, forcing $u=0$.
Thus its existence argument for $N=5$ appears to require
further justification.
\end{rem}

Combining Theorem~\ref{thm-main} with the results of Mederski
\cite[Theorem~1.3]{Mederski2020} and Jeanjean and Lu
\cite[Theorem~1.4 and Remark~6.1]{JeanjeanLu2020}, we obtain infinitely many
nonradial solutions of \eqref{mainequation}, distinct up to rotations,
for each $N\ge4$ under the Berestycki--Lions conditions \eqref{eq-bl-origin}--\eqref{eq-bl-positive}.

From now on, we set $N=5$, so that $2^*=10/3$.
To prove Theorem~\ref{thm-main}, we recall Ikoma's symmetric
mountain pass theorem \cite[Theorem~2.4]{Ikoma2020} in the following form
{(see also \cite{BieganowskiStrzelecki2026})}.
Let $E$ be a real Banach space with dual space $E^*$ and
$(S_\theta)_{\theta\in\R}$ a strongly continuous group of bounded
linear operators on $E$, in the sense that
\begin{equation}\label{eq-abstract-group}
 \begin{gathered}
 S_0=\operatorname{Id}_E,\ \ S_{\theta+\eta}=S_\theta S_\eta,
 \ \ \forall\,\theta,\eta\in\R,\\
 \lim_{\theta\to\theta_0}\norm{S_\theta u-S_{\theta_0}u}_E=0,
 \ \ \forall\,u\in E,\ \ \theta_0\in\R.
 \end{gathered}
\end{equation}
Let $\Phi\in C^1(E,\R)$ and define
\begin{equation}\label{eq-abstract-augmented}
 \widetilde\Phi(\theta,u):=\Phi(S_\theta u),
 \ \ (\theta,u)\in\R\times E.
\end{equation}
If $\widetilde\Phi\in C^1(\R\times E,\R)$, we say that $\Phi$
satisfies the Palais--Smale--Pohozaev condition at level $c>0$,
denoted by $(\mathrm{PSP})_c$, if any sequence $(u_n)\subset E$
satisfying
\begin{equation}\label{eq-abstract-psp}
 \Phi(u_n)\to c,\ \ \norm{\Phi'(u_n)}_{E^*}\to0,
 \ \ \partial_\theta\widetilde\Phi(0,u_n)\to0
\end{equation}
as $n\to+\infty$ has a subsequence converging strongly in $E$.

\begin{thmletter}[{\cite[Theorem~2.4]{Ikoma2020}}]
\label{lem-ikoma}
Suppose $\Phi$ is even, $\widetilde\Phi\in C^1(\R\times E,\R)$,
and $\Phi$ satisfies $(\mathrm{PSP})_c$ for each $c>0$ as well as
the following two geometric conditions.
\begin{enumerate}
 \item[(i)] There exists $r_0>0$ such that
 \[
  \inf_{\substack{u\in E\\ \norm{u}_E=r_0}}\Phi(u)>0=\Phi(0).
 \]

 \item[(ii)] For each integer $k\ge1$, there exists a continuous
 odd map $\gamma_k:S^{k-1}\to E$ such that
 \[
  \max_{\sigma\in S^{k-1}}\Phi(\gamma_k(\sigma))<0,
  \ \ \gamma_k(S^{k-1})\subset\{u\in E:\,\norm{u}_E>r_0\},
 \]
 where $S^{k-1}:=\{\sigma\in\R^k:\,|\sigma|=1\}$.
\end{enumerate}
Then $\Phi$ has a sequence of critical points $(u_k)_{k\ge1}\subset E$
such that $\partial_\theta\widetilde\Phi(0,u_k)=0$ for each $k\ge1$
and $\Phi(u_k)\to+\infty$ as $k\to+\infty$.
\end{thmletter}

The main difficulty in proving Theorem~\ref{thm-main} is to
construct a closed subspace $X\subset H^1(\R^5)$ such that
the embedding $X\hookrightarrow L^p(\R^5)$ is compact
for any $2<p<2^*$ and each nonzero function in $X$
is nonradial and sign-changing, and to verify
the geometric conditions (i) and (ii) of
Theorem~\ref{lem-ikoma} in $X$.
We carry out the proof of Theorem~\ref{thm-main} in the following three steps.

As the first step, we construct a closed subspace $X$ of $H^1(\R^5)$
such that each nonzero function in $X$ is nonradial and sign-changing
and the embedding $X\hookrightarrow L^p(\R^5)$ is compact
for any $p\in(2,2^*)$.
For this purpose, we identify $\R^5$ with the matrix space
\begin{equation}\label{eq-intro-matrix-space}
 V:=\{Z\in\R^{3\times3}:\,Z^\top=Z,\ \ \tr Z=0\},
\end{equation}
and define
\[
 X:=\bigl\{v\in H^1(\R^5):\,
 v(RZR^\top)=v(Z),\ \ v(-Z)=-v(Z)\bigr\},
\]
where the identities hold for each $R\in\SO(3)$ and almost every
$Z\in V$.  Equivalently, $v\in X$ if and only if, after choosing
an invariant representative, it can be written as
\[
v(Z)=\psi(\tr(Z^2),\det Z),
\qquad \psi(s,-t)=-\psi(s,t),
\]
where $\psi$ is measurable on
$\{(\tr(Z^2),\det Z):\,Z\in V\}$.
Indeed, the condition $\tr Z=0$ gives
\[
 \det(\lambda I_3-Z)
 =\lambda^3-\frac12\tr(Z^2)\lambda-\det Z,
\]
where $I_3$ denotes the $3\times3$ identity matrix.
Hence $(\tr(Z^2),\det Z)$ determine the eigenvalues of $Z$
and therefore its $\SO(3)$-conjugacy class.
Moreover, replacing $Z$ by $-Z$ preserves $\tr(Z^2)$
and reverses the sign of $\det Z$, which gives
the stated oddness condition on $\psi$.  The compact embedding of $X$ is proved in
Section~\ref{sec-symmetry} by applying
\cite[Theorem~3.5]{BiliottiSiciliano2021}
to the $\SO(3)$-conjugation action.

The second step of proving Theorem~\ref{thm-main} is to verify
the Palais--Smale--Pohozaev condition at each positive energy level.
Following \cite[Remark~6.1]{JeanjeanLu2020}, we truncate $g$ to
an odd function $f$ satisfying $|f(s)|/|s|^{2^*-1}\to0$ as
$|s|\to+\infty$.
For the energy functional associated with $f$ on $X$, let $(v_n)$
be a Palais--Smale--Pohozaev sequence at a level $c>0$.
Applying the Pohozaev condition and the Sobolev inequality,
we then prove that $(v_n)$ is bounded in $X$.
We therefore use the compact embedding $X\hookrightarrow L^p(\R^5)$
for any $2<p<2^*$ established in the first step to prove that
$(v_n)$ has a subsequence converging strongly in $X$.

As the last step of proving Theorem~\ref{thm-main}, we establish
the existence of infinitely many nonradial sign-changing solutions
for \eqref{mainequation}.
We use the function $Z\mapsto\det Z$ on the matrix space $V$
defined by \eqref{eq-intro-matrix-space} to construct test functions
in $X$ supported in disjoint pairs of cones.
For each integer $k\ge1$, we then establish a continuous odd map
$\gamma_k:S^{k-1}\to X$ using spatial dilations, so that
the energy functional associated with $f$ is negative on
$\gamma_k(S^{k-1})$.
Applying Theorem~\ref{lem-ikoma}, we then obtain critical points $u_j$
of the energy functional associated with $f$ on $X$.
We finally use the symmetries of $X$ and the properties of $f$
to prove that each $u_j$ is a weak solution of \eqref{mainequation}
and $J(u_j)\to+\infty$ as $j\to+\infty$.

The paper is organized as follows.
In Section~\ref{sec-symmetry}, we construct the subspace
$X\subset H^1(\R^5)$ and prove that the embedding
$X\hookrightarrow L^p(\R^5)$ is compact for any $2<p<2^*$.
Section~\ref{sec-compactness} is devoted to verifying the
Palais--Smale--Pohozaev condition at each positive energy level.
In Section~\ref{sec-multiplicity}, we complete the proof of
Theorem~\ref{thm-main}.

\section{A symmetry space for nonradial solutions}
\label{sec-symmetry}

The purpose of this section is to construct a closed subspace
$X\subset H^1(\R^5)$ for the proof of Theorem~\ref{thm-main}.
We show that each nonzero function in $X$ is nonradial and
sign-changing. We also establish the compact embedding
$X\hookrightarrow L^p(\R^5)$ for any $2<p<2^*$.

Define the matrix space
\begin{equation}\label{eq-matrix-space}
 V:=\Sym_0(3,\R)
 =\{Z\in\R^{3\times3}:\,Z^\top=Z,\ \ \tr Z=0\},
\end{equation}
with the inner product
\begin{equation}\label{eq-matrix-inner-product}
 \langle Z,W\rangle:=\tr(ZW),
 \ \ \forall\,Z,W\in V.
\end{equation}
Note that each $Z\in V$ has the form
\[
 Z=\begin{pmatrix}
  a_1 & a_2 & a_3\\
  a_2 & a_4 & a_5\\
  a_3 & a_5 & -a_1-a_4
 \end{pmatrix},
 \ \ a_1,\ldots,a_5\in\R.
\]
Thus $\dim V=5$. Fixing an orthonormal basis
$E_1,\ldots,E_5$ of $V$, we can identify $\R^5$ with $V$
by the linear isometry
\[
 x=(x_1,\ldots,x_5)\longmapsto Z=\sum_{i=1}^5x_iE_i.
\]

For each $R\in\SO(3)$, define the linear map $\rho(R):V\to V$
as in \cite[Section~5.2]{BiliottiSiciliano2021} by
\[
 \rho(R)Z:=RZR^\top.
\]
Indeed, if $Z\in V$, then $RZR^\top$ is symmetric and
$\tr(RZR^\top)=\tr Z=0$, so that $\rho(R)$ is well defined.
Moreover, $\rho(R)$ preserves the inner product \eqref{eq-matrix-inner-product},
since
\begin{equation}\label{rhoRZ}
 \langle\rho(R)Z,\rho(R)W\rangle
 =\tr(RZWR^\top)=\tr(ZW)=\langle Z,W\rangle,
 \ \ \forall\,Z,W\in V.
\end{equation}
Under the identification $V\simeq\R^5$, it also follows from
\eqref{rhoRZ} that $\rho(R)\in O(5)$ for each $R\in\SO(3)$.
Since $\rho(R)E_i=RE_iR^\top$ depends continuously on $R$
for each basis vector $E_i$ of $V$, we obtain that
$\rho:\SO(3)\to O(5)$ is continuous.
Moreover, for any $R,S\in\SO(3)$ and $Z\in V$, we have
\begin{equation}\label{rhoRSZ}
 \rho(RS)Z=R(SZS^\top)R^\top=\rho(R)\rho(S)Z.
\end{equation}
It therefore follows from \eqref{rhoRSZ} that $\rho$ is a continuous group homomorphism.
We set
\begin{equation}\label{eq-matrix-action}
 H:=\rho(\SO(3)),\ \ \tau:=-\operatorname{Id}_V,
\end{equation}
and define the subspace $X\subset H^1(\R^5)$ by
\begin{equation}\label{eq-symmetry-space}
 X:=\bigl\{v\in H^1(\R^5):\,
 v\circ\tau=-v,\ \ v\circ h=v,\ \ \forall\,h\in H\bigr\},
\end{equation}
where $(v\circ\tau)(x)=v(-x)$ and $(v\circ h)(x)=v(hx)$
for each $h\in H$ and almost every $x\in\R^5$.

To prove that the embedding $X\hookrightarrow L^p(\R^5)$ is compact
for any $2<p<2^*$, we first verify that $H$ satisfies the hypotheses
of \cite[Theorem~3.5]{BiliottiSiciliano2021} in the following lemma. 

\begin{lem}\label{lem-group-properties}
Let $H$ be defined by \eqref{eq-matrix-action}.
Then $H$ is a compact connected subgroup of $O(5)$ with
$\dim H=3$, and
\begin{equation}\label{eq-fixed-space}
 \operatorname{Fix}(H):=\{x\in\R^5:\,hx=x,\ \ \forall\,h\in H\}
 =\{0\}.
\end{equation}
\end{lem}

\begin{proof}
Since $\rho$ is continuous on the compact connected group $\SO(3)$,
$H=\rho(\SO(3))$ is compact and connected.
In particular, $H$ is closed in $O(5)$.
To prove that $\dim H=3$, suppose $R\in\ker\rho$. Then
$RZR^\top=Z$ for any $Z\in V$. Taking $Z=yy^\top-\tfrac13I_3\in V$,
where $I_3$ denotes the $3\times3$ identity matrix, 
we thus obtain that
\begin{equation}\label{eq-kernel-test}
 R\bigl(yy^\top-\tfrac13I_3\bigr)R^\top
 =yy^\top-\tfrac13I_3,\ \ \forall\,y\in S^2.
\end{equation}
Since $RR^\top=I_3$, we deduce from \eqref{eq-kernel-test} that
\begin{equation}\label{eq-kernel-projection}
 (Ry)(Ry)^\top=yy^\top,\ \ \forall\,y\in S^2.
\end{equation}
Multiplying both sides of \eqref{eq-kernel-projection} on the right
by $y$, we obtain that
\begin{equation}\label{eq-kernel-vector}
 (y^\top Ry)Ry=y,\ \ \forall\,y\in S^2.
\end{equation}
Taking the Euclidean norm in both sides of \eqref{eq-kernel-vector},
we then obtain that $|y^\top Ry|\,|Ry|=|y|$.
Since $|Ry|=|y|=1$, the continuous function $y\mapsto y^\top Ry$
takes values in $\{-1,1\}$ and is therefore constant on the
connected sphere $S^2$. It then follows from \eqref{eq-kernel-vector}
that $R=I_3$ or $R=-I_3$. Since $\det R=1$, we have $R=I_3$
and hence $\ker\rho=\{I_3\}$. Thus $\rho$ is injective and
$\dim H=\dim\SO(3)=3$.

We next prove \eqref{eq-fixed-space}.
Let $x=(x_1,\ldots,x_5)\in\operatorname{Fix}(H)$ and set
$Z:=\sum_{i=1}^5 x_iE_i\in V$. Then $RZR^\top=Z$ for each $R\in\SO(3)$.
Suppose $y,z\in\R^3$ are any two unit eigenvectors of $Z$ with
eigenvalues $\lambda$ and $\mu$, respectively.
Since $\SO(3)$ acts transitively on $S^2$, we may choose
$R\in\SO(3)$ such that $Rz=y$. We then calculate that
\[
 \lambda=y^\top Zy=y^\top RZR^\top y
 =(R^\top y)^\top Z(R^\top y)=z^\top Zz=\mu.
\]
Thus all eigenvalues of $Z$ are equal. Since $Z$ is symmetric,
we have $Z=\lambda I_3$. It then follows that $3\lambda=\tr Z=0$,
so that $Z=0$ and hence $x=0$. This proves \eqref{eq-fixed-space},
which completes the proof of Lemma~\ref{lem-group-properties}.
\end{proof}

We next establish the following properties of the space $X$
defined in \eqref{eq-symmetry-space}.

\begin{lem}\label{lem-nonradial}
Suppose $X$ is defined by \eqref{eq-symmetry-space}.
Then $X$ is a closed subspace of $H^1(\R^5)$,
$v(t\,\cdot)\in X$ for any $v\in X$ and $t>0$,
and each nonzero function $v\in X$ is nonradial and sign-changing. 
Moreover, the embedding
\begin{equation}\label{eq-compact-embedding}
 X\hookrightarrow L^p(\R^5),\ \ 2<p<2^*,
\end{equation}
is compact.
\end{lem}

\begin{proof}
Suppose $v_n\in X$ and $v_n\to v$ in $H^1(\R^5)$ as $n\to+\infty$.
Since each $T\in H\cup\{\tau\}$ is orthogonal, we have
\begin{equation}\label{eq-composition-L2-limit}
 \norm{v_n\circ T-v\circ T}_{L^2(\R^5)}
 =\norm{v_n-v}_{L^2(\R^5)}\to0
 \ \ \text{as}\ \ n\to+\infty.
\end{equation}
We then deduce from \eqref{eq-symmetry-space}
and \eqref{eq-composition-L2-limit} that
\[
 \begin{aligned}
  v\circ\tau
  &=\lim_{n\to+\infty}(v_n\circ\tau)
   =\lim_{n\to+\infty}(-v_n)=-v,\\
  v\circ h
  &=\lim_{n\to+\infty}(v_n\circ h)
   =\lim_{n\to+\infty}v_n=v,\ \ \forall\,h \in H.
 \end{aligned}
\]
Thus $v\in X$, which proves that $X$ is closed in $H^1(\R^5)$.

For any $v\in X$, $t>0$ and $h\in H$, we have
\[
 v(t\tau x)=v(\tau(tx))=-v(tx),
 \ \ v(thx)=v(h(tx))=v(tx)
 \,\ \ \text{a.e. in}\ \ \R^5.
\]
It follows from \eqref{eq-symmetry-space} that
$v(t\,\cdot)\in X$ for any $v\in X$ and $t>0$.

Let $v\in X\setminus\{0\}$ and set $v_+:=\max\{v,0\}$ and
$v_-:=\max\{-v,0\}$. It follows from \eqref{eq-symmetry-space}
that $v\circ\tau=-v$ and hence $v_+\circ\tau=v_-$.
Since $\tau$ is orthogonal, we may change variables $x=\tau y$
in the integral of $v_+^2$ and obtain that
\[
 \int_{\R^5}v_+(x)^2\dd x
 =\int_{\R^5}v_+(\tau y)^2\dd y
 =\int_{\R^5}v_-(y)^2\dd y.
\]
Integrating $v^2=v_+^2+v_-^2$ over $\R^5$, we then obtain that
\[
 \norm{v_+}_{L^2(\R^5)}^2
 =\norm{v_-}_{L^2(\R^5)}^2
 =\tfrac12\norm{v}_{L^2(\R^5)}^2>0, 
\]
and hence $v$ is sign-changing.

We next prove that $v$ is nonradial about any point of $\R^5$.
On the contrary, suppose $v$ is radial about some $a\in\R^5$. 
Then $v(x+2a)=v(-x)$ for almost every $x\in\R^5$.
We deduce from \eqref{eq-symmetry-space} that
\begin{equation}\label{eq-radial-shift}
 v(x+2a)=-v(x),\ \ v(x+4a)=v(x)
 \,\ \ \text{a.e. in}\ \ \R^5.
\end{equation}
If $a=0$, the first equality in \eqref{eq-radial-shift} gives
$v=0$ almost everywhere in $\R^5$.
If $a\ne0$, the second equality in \eqref{eq-radial-shift} gives
a nonzero period $4a$ of $v$.
Both cases contradict the fact that $v\in L^2(\R^5)\setminus\{0\}$.
This proves that $v$ is nonradial about any point of $\R^5$.

Finally, it follows from Lemma~\ref{lem-group-properties} that
$H$ is closed and connected with $\dim H=3$ and
$\operatorname{Fix}(H)=\{0\}$.
Since \(v\circ h=v\) for any \(v\in X\) and \(h\in H\), we deduce from
\cite[Theorem~3.5]{BiliottiSiciliano2021} that the embedding
\eqref{eq-compact-embedding} is compact. This completes the proof
of Lemma~\ref{lem-nonradial}.
\end{proof}

\section{Compactness}\label{sec-compactness}

The purpose of this section is to verify the Palais--Smale--Pohozaev
condition on $X$ at each positive energy level.
To define the energy functional, we first truncate the nonlinearity
$g$ in \eqref{mainequation} as in
\cite[Remark~6.1]{JeanjeanLu2020}.

\begin{lem}\label{lem-truncation}
Suppose $g\in C(\R)$ is odd and satisfies
\eqref{eq-bl-origin}--\eqref{eq-bl-positive}.
Then there exists a continuous odd function
$f:\R\to\R$, with primitive $F(s):=\int_0^s f(t)\dd t$,
satisfying \eqref{eq-bl-origin}, \eqref{eq-bl-positive} and
\begin{equation}\label{eq-absolute-growth}
 \lim_{|s|\to+\infty}
 \frac{|f(s)|}{|s|^{2^*-1}}=0.
\end{equation}
Moreover, each weak solution $u\in H^1(\R^5)$ of
\begin{equation}\label{eq-truncated}
 -\Delta u=f(u)\,\ \ \text{in}\ \ \R^5
\end{equation}
satisfies
\begin{equation}\label{eq-truncation-preserves}
 g(u)=f(u),
 \ \ G(u)=F(u)
 \,\ \ \text{a.e. in}\ \ \R^5,
\end{equation}
and hence solves \eqref{mainequation}.
\end{lem}

\begin{proof}
Choose $\xi>0$ as in \eqref{eq-bl-positive} such that $G(\xi)>0$ and define
\[
 b:=\max\bigl\{s\in[0,\xi]:\,G(s)=\tfrac12 G(\xi)\bigr\}.
\]
Since $G(0)=0<G(\xi)$, we have $0<b<\xi$ and
$G(s)>G(\xi)/2$ for any $b<s\le\xi$.
Applying the mean value theorem on $[b,\xi]$, we can choose
$a\in(b,\xi)$ such that $g(a)>0$ and $G(a)>0$.
If $g$ has no zero point in $[a,+\infty)$, set $f=g$.
Then $g(s)>0$ for any $s\ge a$ and $g$ is odd, and
it follows from \eqref{eq-bl-growth} that
\eqref{eq-absolute-growth} holds.
The remaining conclusions hold because $f=g$ and $F=G$,
which completes the proof of Lemma~\ref{lem-truncation} in this case.

If $g$ has a zero point in $[a,+\infty)$, define
\begin{equation}\label{eq-truncation-first-zero}
 S:=\min\{s\ge a:\,g(s)=0\}.
\end{equation}
Since $g(a)>0$, we deduce from \eqref{eq-truncation-first-zero}
that $S>a$ and $g(s)>0$ for any $a\le s<S$, and hence
$G(S)>G(a)>0$. Define
\begin{equation}\label{eq-truncation-nonlinearity}
 f(s):=
 \begin{cases}
  g(s), & |s|\le S,\\
  0,    & |s|>S.
 \end{cases}
\end{equation}
It follows from \eqref{eq-truncation-first-zero} and
\eqref{eq-truncation-nonlinearity} that $f$ is continuous and odd
and satisfies \eqref{eq-bl-origin}.
Moreover, $F(S)=G(S)>0$ and $f(s)=0$ for any $|s|>S$.
This proves that $f$ satisfies \eqref{eq-bl-positive}
and \eqref{eq-absolute-growth}.
Suppose $u\in H^1(\R^5)$ solves \eqref{eq-truncated}.
Since $f$ is continuous on $[-S,S]$, it follows from
\eqref{eq-bl-origin} and \eqref{eq-truncation-nonlinearity}
that there exists $C>0$ such that $|f(s)|\le C|s|$ for any $s\in\R$.
Thus
\[
\norm{f(u)}_{L^2(\R^5)}\le C\norm{u}_{L^2(\R^5)}<+\infty. 
\]
Testing \eqref{eq-truncated} with
$(u-S)_+$ and $(-u-S)_+$, we then deduce from
\eqref{eq-truncation-nonlinearity} that
\begin{equation}\label{eq-truncation-tests}
 \int_{\R^5}|\nabla(u-S)_+|^2\dd x
 =\int_{\R^5}|\nabla(-u-S)_+|^2\dd x=0.
\end{equation}
Since $(u-S)_+,(-u-S)_+\in L^2(\R^5)$, it follows from
\eqref{eq-truncation-tests} that $(u-S)_+=(-u-S)_+=0$ 
almost everywhere in $\R^5$, and hence
\begin{equation}\label{eq-truncation-solution-bound}
 |u|\le S
 \,\ \ \text{a.e. in}\ \ \R^5.
\end{equation}
We then deduce from \eqref{eq-truncation-nonlinearity} and
\eqref{eq-truncation-solution-bound} that
\eqref{eq-truncation-preserves} holds. Thus $u$ solves
\eqref{mainequation}, which completes the proof of
Lemma~\ref{lem-truncation}.
\end{proof}

Fix the function $f$ in Lemma~\ref{lem-truncation} for the
rest of the paper. It follows from \eqref{eq-bl-origin} and
\eqref{eq-absolute-growth} that there exists $C>0$ such that
\begin{equation}\label{eq-global-growth}
 |f(s)|\le C(|s|+|s|^{2^*-1}),
 \ \ |F(s)|\le C(s^2+|s|^{2^*})\ \ \text{for any}\ \ s\in\R.
\end{equation}
Define
\begin{equation}\label{eq-ab-energy}
 A(v):=\int_{\R^5}|\nabla v|^2\dd x,
 \ \ B(v):=\int_{\R^5}F(v)\dd x,
 \ \ v\in H^1(\R^5).
\end{equation}
We also define the energy functional associated with
\eqref{eq-truncated} by
\begin{equation}\label{eq-truncated-energy}
 I(v):=\frac12A(v)-B(v),
 \ \ v\in H^1(\R^5).
\end{equation}
By the continuity of $f$ and the Sobolev embedding
$H^1(\R^5)\hookrightarrow L^{2^*}(\R^5)$,
we deduce from \eqref{eq-global-growth} that
$B,I\in C^1(H^1(\R^5),\R)$ and
\begin{equation}\label{eq-energy-derivative}
 I'(v)[\varphi]
 =\int_{\R^5}\nabla v\cdot\nabla\varphi\dd x
 -\int_{\R^5}f(v)\varphi\dd x,
 \ \ \forall\,v,\varphi\in H^1(\R^5).
\end{equation}
Since $f$ is odd, $B$ and $I$ are even.

For each $\theta\in\R$,
define the linear operator $T_\theta:H^1(\R^5)\to H^1(\R^5)$ by
\begin{equation}\label{eq-scaling-action}
 (T_\theta u)(x):=u(e^{-\theta}x)
 \,\ \ \text{a.e. in}\ \ \R^5.
\end{equation}
Taking $t=e^{-\theta}$ in Lemma~\ref{lem-nonradial}, we then obtain
that $T_\theta u\in X$ for any $u\in X$.
Define $\widetilde I:\R\times X\to\R$ by
$\widetilde I(\theta,u):=I(T_\theta u)$.
Changing variables $y=e^{-\theta}x$ in $A(T_\theta u)$ and
$B(T_\theta u)$, we deduce from \eqref{eq-truncated-energy} that
\begin{equation}\label{eq-augmented-energy}
 \widetilde I(\theta,u)=I(T_\theta u)
 =\frac12e^{3\theta}A(u)-e^{5\theta}B(u),
 \ \ (\theta,u)\in\R\times X.
\end{equation}
We also define
\begin{equation}\label{eq-pohozaev-functional}
 P(u):=\frac32A(u)-5B(u),\ \ u\in X.
\end{equation}

Equip $X$ with the norm
\[
 \norm{v}_X:=\norm{v}_{H^1(\R^5)}
 =\Bigl(\int_{\R^5}\bigl(|\nabla v|^2+|v|^2\bigr)\dd x\Bigr)^{1/2},
 \ \ v\in X,
\]
and denote by $X^*$ the dual space of $X$, with the dual norm given by
\[
 \norm{\ell}_{X^*}
 =\sup_{\substack{\varphi\in X\\ \norm{\varphi}_X\le1}}
 |\ell[\varphi]|,
 \ \ \ell\in X^*.
\]

We next establish the following properties of $T_\theta$
and $\widetilde I$.

\begin{lem}\label{lem-scaling}
Let $T_\theta$, $\widetilde I$ and $P$ be defined by
\eqref{eq-scaling-action}, \eqref{eq-augmented-energy} and
\eqref{eq-pohozaev-functional}, respectively.
Then the family $(T_\theta|_X)_{\theta\in\R}$ forms a strongly
continuous group of bounded linear operators on $X$. Moreover,
$\widetilde I\in C^1(\R\times X,\R)$ and
\begin{equation}\label{eq-augmented-derivative}
 D\widetilde I(0,u)[a,\varphi]
 =aP(u)+I'(u)[\varphi],
 \ \ \forall\,u\in X,\ \ (a,\varphi)\in\R\times X.
\end{equation}
\end{lem}

\begin{proof}
For any $\theta\in\R$ and $u\in H^1(\R^5)$, the chain rule gives
\[
 \nabla(T_\theta u)(x)
 =e^{-\theta}(\nabla u)(e^{-\theta}x)
 \,\ \ \text{a.e. in}\ \ \R^5.
\]
Changing variables $y=e^{-\theta}x$,
we then obtain that
\begin{equation}\label{eq-scaling-norm}
 \begin{aligned}
 \norm{T_\theta u}_{H^1(\R^5)}^2
 &=\int_{\R^5}
   \bigl(e^{-2\theta}|\nabla u(e^{-\theta}x)|^2
   +|u(e^{-\theta}x)|^2\bigr)\dd x\\
 &=e^{5\theta}\int_{\R^5}
   \bigl(e^{-2\theta}|\nabla u(y)|^2+|u(y)|^2\bigr)\dd y\\
 &=e^{3\theta}A(u)+e^{5\theta}\norm{u}_{L^2(\R^5)}^2.
 \end{aligned}
\end{equation}
It follows from \eqref{eq-scaling-norm} that each $T_\theta$ is a
bounded linear operator on $X$. We also deduce from
\eqref{eq-scaling-action} that
\[
 T_0\rvert_X=\operatorname{Id}_X;
 \ \ T_{\theta_1}T_{\theta_2}=T_{\theta_1+\theta_2},
 \ \ \forall\,\theta_1,\theta_2\in\R.
\]
Hence $T_\theta^{-1}=T_{-\theta}$ for each $\theta\in\R$,
so that $(T_\theta|_X)_{\theta\in\R}$ forms a group on $X$.

For any $v\in C_c^\infty(\R^5)$, choose $R>0$ such that
$\supp v\subset B_R(0)$. Then, for any $\theta_0\in\R$ and
$|\theta-\theta_0|\le1$, we have
\[
 (T_\theta v)(x)=0,\ \ \nabla(T_\theta v)(x)=0
 \ \ \text{for any}\ \ |x|\ge e^{\theta_0+1}R.
\] Applying the dominated convergence theorem
to $(T_\theta v)(x)$ and $\nabla(T_\theta v)(x)$,
we then obtain that
\[
 T_\theta v\to T_{\theta_0}v
 \,\ \ \text{in}\ \ H^1(\R^5)
 \ \ \text{as}\ \ \theta\to\theta_0.
\]
It follows from \eqref{eq-scaling-norm} that for any $M>0$ and $u\in H^1(\R^5)$,
\begin{equation}\label{eq-uniform-dilation-bound}
 \norm{T_\theta u}_{H^1(\R^5)}^2
 \le e^{5M}\norm{u}_{H^1(\R^5)}^2,
 \ \ \forall\,\theta\in[-M,M].
\end{equation}
Taking $M=|\theta_0|+1$ in \eqref{eq-uniform-dilation-bound}
and using the density of $C_c^\infty(\R^5)$ in $H^1(\R^5)$,
we conclude that $T_\theta u\to T_{\theta_0}u$ in $X$
as $\theta\to\theta_0$ for any $u\in X$.
This proves the strong continuity of $(T_\theta)_{\theta\in\R}$ on $X$.

Since $A$ and $B$ defined in \eqref{eq-ab-energy}
belong to $C^1(H^1(\R^5),\R)$, it follows from
\eqref{eq-augmented-energy} that $\widetilde I\in C^1(\R\times X,\R)$.
Differentiating \eqref{eq-augmented-energy} at $(0,u)$, we then obtain that
\[
 \partial_\theta\widetilde I(0,u)=P(u),
 \ \ D_u\widetilde I(0,u)[\varphi]=I'(u)[\varphi],
 \ \ \forall\,u,\varphi\in X.
\]
This proves \eqref{eq-augmented-derivative}, which completes the proof
of Lemma~\ref{lem-scaling}.
\end{proof}

Taking $E=X$, $\Phi=I|_X$ and $S_\theta=T_\theta|_X$,
we then deduce from \eqref{eq-abstract-psp} and
\eqref{eq-augmented-derivative} that for any $c>0$,
$I|_X$ satisfies $(\mathrm{PSP})_c$ if and only if any sequence
$(u_n)\subset X$ satisfying
\begin{equation}\label{eq-psp-definition}
 I(u_n)\to c,\ \ \norm{I'(u_n)|_X}_{X^*}\to0,
 \ \ P(u_n)\to0
 \ \ \text{as}\ \ n\to+\infty
\end{equation}
has a subsequence converging strongly in $X$.

To verify $(\mathrm{PSP})_c$, we first decompose the nonlinearity $f$.
It follows from Lemma~\ref{lem-truncation} and \eqref{eq-bl-origin}
that there exist $\mu,\delta>0$ such that
\begin{equation}\label{eq-negative-near-zero}
 f(s)+\mu s<0
 \ \ \text{for any}\ \ 0<s\le\delta.
\end{equation}
Following the arguments in \cite{BerestyckiLions1983I,Mederski2020}, 
we define
\begin{equation}\label{eq-nonlinearity-decomposition}
 \begin{aligned}
  f_1(s)&:=
  \begin{cases}
   \max\{f(s)+\mu s,0\}, & s\ge0,\\
   \min\{f(s)+\mu s,0\}, & s<0,
  \end{cases}\\
  f_2(s)&:=f_1(s)-f(s),\ \ s\in\R.
 \end{aligned}
\end{equation}
Since $f$ is odd, both $f_1$ and $f_2$ are odd.
We also define
\[
 F_i(s):=\int_0^s f_i(t)\dd t,\ \ s\in\R,\ \ i=1,2,
\]
so that $F=F_1-F_2$.
We then deduce from \eqref{eq-absolute-growth},
\eqref{eq-negative-near-zero} and \eqref{eq-nonlinearity-decomposition} that
\begin{equation}\label{eq-decomposition-estimates}
 \begin{gathered}
 f_2(s)s\ge\mu s^2,\ \ F_2(s)\ge\frac{\mu}{2}s^2,
 \ \ s\in\R,\\
 f_1(s)=F_1(s)=0,\ \ s\in[-\delta,\delta];
 \ \ 0\le F_1(s)\le C|s|^{2^*},\ \ s\in\R,\\
 \frac{f_1(s)s}{|s|^{2^*}}\to0
 \ \ \text{as}\ \ |s|\to+\infty.
 \end{gathered}
\end{equation}

Following the averaging argument in \cite[Section~5]{Palais1979},
we define $\mathcal P:H^1(\R^5)\to H^1(\R^5)$ by
\begin{equation}\label{eq-averaging}
 (\mathcal P\varphi)(x):=\frac12\int_H
 [\varphi(hx)-\varphi(\tau hx)]\dd h
 \,\ \ \text{a.e. in}\ \ \R^5,
\end{equation}
where $\varphi\in H^1(\R^5)$ and $\dd h$ denotes the normalized
Haar measure on $H$.

\begin{lem}\label{lem-averaging}
Let $\mathcal P$ be defined by \eqref{eq-averaging}.
Then $\mathcal P$ is a bounded linear projection
from $H^1(\R^5)$ onto $X$ and satisfies
\begin{equation}\label{eq-projection-bound}
 \norm{\mathcal P\varphi}_X\le\norm{\varphi}_{H^1(\R^5)},
 \ \ \forall\,\varphi\in H^1(\R^5).
\end{equation}
Moreover, for any $v\in X$ and $\varphi\in H^1(\R^5)$,
\begin{equation}\label{eq-residual-average}
 I'(v)[\varphi]=I'(v)[\mathcal P\varphi].
\end{equation}
\end{lem}

\begin{proof}
We first show that $\mathcal P\varphi\in H^1(\R^5)$
for any $\varphi\in H^1(\R^5)$.
For each $h\in H$, both $h$ and $\tau h$ are orthogonal, so that
\begin{equation}\label{eq-composition-H1-norm}
 \norm{w\circ h}_{H^1(\R^5)}
 =\norm{w\circ(\tau h)}_{H^1(\R^5)}
 =\norm{w}_{H^1(\R^5)},
 \ \ \forall\,w\in H^1(\R^5).
\end{equation}
For any $\varphi\in C_c^\infty(\R^5)$, we obtain from the dominated
convergence theorem that the maps
\begin{equation}\label{eq-composition-maps}
 h\mapsto\varphi\circ h,\ \ h\mapsto\varphi\circ(\tau h),\ \ h\in H,
\end{equation}
are continuous from $H$ to $H^1(\R^5)$.
Using the density of $C_c^\infty(\R^5)$ in $H^1(\R^5)$,
we deduce from \eqref{eq-composition-H1-norm} that the maps
in \eqref{eq-composition-maps} are continuous in the $H^1(\R^5)$
norm for any $\varphi\in H^1(\R^5)$.
Since $H$ is compact, it follows from \eqref{eq-averaging}
that $\mathcal P\varphi\in H^1(\R^5)$.

For any $k\in H$, changing variables $h'=hk$ and using the
right invariance of $\dd h$, we obtain from \eqref{eq-averaging} that
\[
 \begin{aligned}
  (\mathcal P\varphi)(kx)
  &=\frac12\int_H
    [\varphi(hkx)-\varphi(\tau hkx)]\dd h\\
  &=\frac12\int_H
    [\varphi(h'x)-\varphi(\tau h'x)]\dd h'
   =(\mathcal P\varphi)(x)
   \,\ \ \text{a.e. in}\ \ \R^5.
 \end{aligned}
\]
Since $\tau h=h\tau$ for each $h\in H$ and
$\tau^2=\operatorname{Id}_V$, it also follows from
\eqref{eq-averaging} that
$(\mathcal P\varphi)\circ\tau=-\mathcal P\varphi$.
Thus $\mathcal P\varphi\in X$.
For any $v\in X$, it follows from \eqref{eq-symmetry-space} that
$v\circ h=v$ and $v\circ(\tau h)=-v$ for each $h\in H$.
We therefore deduce from \eqref{eq-averaging} that $\mathcal Pv=v$.
Applying the triangle inequality, we then deduce from \eqref{eq-averaging}
and \eqref{eq-composition-H1-norm} that \eqref{eq-projection-bound} holds.
Thus $\mathcal P$ is a bounded linear projection onto $X$.

Since $f$ is odd, changing variables $y=hx$ and $y=\tau hx$,
respectively, we obtain from \eqref{eq-energy-derivative} that
for any $v\in X$, $\varphi\in H^1(\R^5)$ and $h\in H$,
\begin{equation}\label{eq-derivative-symmetry}
 I'(v)[\varphi\circ h]=I'(v)[\varphi],
 \ \ I'(v)[\varphi\circ(\tau h)]=-I'(v)[\varphi].
\end{equation}
We then deduce from \eqref{eq-averaging} and
\eqref{eq-derivative-symmetry} that
\[
 I'(v)[\mathcal P\varphi]
 =\frac12\int_H
 \bigl(I'(v)[\varphi\circ h]-I'(v)[\varphi\circ(\tau h)]\bigr)\dd h
 =I'(v)[\varphi].
\]
This proves \eqref{eq-residual-average} and completes the proof of
Lemma~\ref{lem-averaging}.
\end{proof}

\begin{lem}\label{lem-positive-part-compact}
Let $f_1$ be defined by \eqref{eq-nonlinearity-decomposition} and
suppose $v_n\rightharpoonup v$ in $X$ as $n\to+\infty$.
Then
\begin{equation}\label{eq-positive-part-convergence}
 \int_{\R^5}f_1(v_n)v_n\dd x\to\int_{\R^5}f_1(v)v\dd x
 \ \ \text{as}\ \ n\to+\infty.
\end{equation}
\end{lem}

\begin{proof}
Define 
\[
\mathcal F(s):=f_1(s)s,\ \ s\in\R.
\]
Since $f$ is continuous, it follows from
\eqref{eq-nonlinearity-decomposition} that $\mathcal F$ is continuous.
We further deduce from \eqref{eq-decomposition-estimates} that
\begin{equation}\label{eq-calF-growth}
 \mathcal F(s)=0,\ \ |s|\le\delta;
 \ \ \mathcal F(s)=o(|s|^{2^*})
 \ \ \text{as}\ \ |s|\to+\infty.
\end{equation}
It follows from \eqref{eq-calF-growth} that for any $\varepsilon>0$,
there exists $R>\delta>0$ such that
\[
 |\mathcal F(s)|\le\varepsilon|s|^{2^*}
 \ \ \text{for any}\ \ |s|\ge R.
\]
Define $\mathcal F_R:=\chi_R\mathcal F$, where $\chi_R:\R\to[0,1]$ is a continuous even function satisfying
\[
 \chi_R(s)=1,\ \ |s|\le R; 
 \ \ \chi_R(s)=0,\ \ |s|\ge2R.
\]
Thus, for each fixed $p\in(2,2^*)$, there exists $C_R>0$ such that
\begin{equation}\label{eq-nonlinear-cutoff}
 |\mathcal F(s)-\mathcal F_R(s)|\le\varepsilon|s|^{2^*},
 \ \ |\mathcal F_R(s)|\le C_R|s|^p,
 \ \ s\in\R.
\end{equation}
It follows from Lemma~\ref{lem-nonradial} that
$v_n\to v$ in $L^p(\R^5)$ as $n\to+\infty$.
Applying the continuity of the Nemytskii map
$w\mapsto\mathcal F_R(w)$ from $L^p(\R^5)$ to $L^1(\R^5)$,
we then obtain that
\[
 \int_{\R^5}\mathcal F_R(v_n)\dd x\to
 \int_{\R^5}\mathcal F_R(v)\dd x
 \ \ \text{as}\ \ n\to+\infty.
\]
Since $(v_n)$ is bounded in $L^{2^*}(\R^5)$, we deduce from
\eqref{eq-nonlinear-cutoff} that
\[
 \limsup_{n\to+\infty}
 \left|\int_{\R^5}\mathcal F(v_n)\dd x-
 \int_{\R^5}\mathcal F(v)\dd x\right|
 \le C\varepsilon,
\]
where $C>0$ is independent of $\varepsilon$.
Setting $\varepsilon\searrow0$, we then conclude that
\eqref{eq-positive-part-convergence} holds, which completes the
proof of Lemma~\ref{lem-positive-part-compact}.
\end{proof}

We next prove that $I|_X$ satisfies $(\mathrm{PSP})_c$ for each $c>0$.

\begin{prop}\label{prop-psp}
Suppose $c>0$ and $(u_n)\subset X$ satisfies
\eqref{eq-psp-definition}. Then, up to a subsequence, there exists
$u\in X\setminus\{0\}$ such that
\begin{equation}\label{eq-psp-conclusion}
 u_n\to u\,\ \ \text{in}\ \ H^1(\R^5)
 \ \ \text{as}\ \ n\to+\infty,
 \ \ I(u)=c,\ \ I'(u)=0,\ \ P(u)=0.
\end{equation}
In particular, $I|_X$ satisfies $(\mathrm{PSP})_c$ for any $c>0$.
\end{prop}

\begin{proof}
We calculate that
\begin{equation}\label{eq-energy-pohozaev}
 5I(v)-P(v)=A(v),\ \ \forall\,v\in X.
\end{equation}
It follows from \eqref{eq-truncated-energy},
\eqref{eq-psp-definition} and \eqref{eq-energy-pohozaev} that
\begin{equation}\label{eq-psp-integral-limits}
 A(u_n)\to5c,
 \ \ B(u_n)\to\frac32c
 \ \ \text{as}\ \ n\to+\infty.
\end{equation}
Since $F=F_1-F_2$, we deduce from \eqref{eq-ab-energy} that
\[
 B(u_n)=\int_{\R^5}\bigl(F_1(u_n)-F_2(u_n)\bigr)\dd x.
\]
Applying the Sobolev inequality
$\norm{u_n}_{L^{2^*}(\R^5)}\le C A(u_n)^{1/2}$,
we then derive from \eqref{eq-decomposition-estimates} that
\begin{equation}\label{eq-psp-l2-bound}
 \frac\mu2\norm{u_n}_{L^2(\R^5)}^2
 \le\int_{\R^5}F_2(u_n)\dd x
 =\int_{\R^5}F_1(u_n)\dd x-B(u_n)
 \le C A(u_n)^{5/3}-B(u_n).
\end{equation}
It therefore follows from \eqref{eq-psp-integral-limits} and
\eqref{eq-psp-l2-bound} that
\[
 \sup_{n\ge1}\norm{u_n}_X<+\infty.
\]
We thus deduce from
Lemma~\ref{lem-nonradial} that there exists $u\in X$ such that,
up to a subsequence, 
\begin{equation}\label{eq-psp-weak}
 \begin{gathered}
  u_n\rightharpoonup u\,\ \ \text{in}\ \ H^1(\R^5),
  \ \ u_n(x)\to u(x)\,\ \ \text{a.e. in}\ \ \R^5,\\
  u_n\to u\,\ \ \text{in}\ \ L^p(\R^5)
  \ \ \text{for any}\ \ 2<p<2^*
 \end{gathered}
\end{equation}
as $n\to+\infty$. 

We next prove that $u$ is a weak solution of \eqref{eq-truncated}.
It follows from \eqref{eq-psp-definition}, \eqref{eq-projection-bound}
and \eqref{eq-residual-average} that
\begin{equation}\label{eq-free-ps-residual}
 \norm{I'(u_n)}_{(H^1(\R^5))^*}
 \le\norm{I'(u_n)|_X}_{X^*}\to0
 \ \ \text{as}\ \ n\to+\infty.
\end{equation}
Define for any $\varphi\in C_c^\infty(\R^5)$, 
\[
E:=\operatorname{supp}\varphi.
\]
We deduce from \eqref{eq-psp-weak} that $u_n\to u$ in
$L^{2^*-1}(E)$ as $n\to+\infty$.
Thus $(|u_n|+|u_n|^{2^*-1})$ is uniformly integrable on $E$,
and so is $(f(u_n))$ in view of \eqref{eq-global-growth}.
Since $f$ is continuous, we have $f(u_n(x))\to f(u(x))$
for almost every $x\in E$ as $n\to+\infty$.
Applying the Vitali convergence theorem, we then obtain that
\[
 f(u_n)\to f(u)\,\ \ \text{in}\ \ L^1(E)
 \ \ \text{as}\ \ n\to+\infty.
\]
Taking $v=u_n$ in \eqref{eq-energy-derivative} and setting
$n\to+\infty$, we deduce from \eqref{eq-psp-weak}
and \eqref{eq-free-ps-residual} that
\[
 \int_{\R^5}\nabla u\cdot\nabla\varphi\dd x
 =\int_{\R^5}f(u)\varphi\dd x.
\]
This proves that $u$ is a weak solution of \eqref{eq-truncated}.

Taking $v=u$ in \eqref{eq-energy-derivative}, we then obtain that
$I'(u)[\varphi]=0$ for any $\varphi\in C_c^\infty(\R^5)$.
Since $I'(u)\in(H^1(\R^5))^*$ and $C_c^\infty(\R^5)$ is dense
in $H^1(\R^5)$, we conclude that $I'(u)=0$.
In particular, $I'(u)[u]=0$, so that
\begin{equation}\label{eq-weak-limit-testing}
 A(u)=\int_{\R^5}f(u)u\dd x.
\end{equation}
Since $(u_n)$ is bounded in $H^1(\R^5)$, we deduce from
\eqref{eq-free-ps-residual} that $I'(u_n)[u_n]\to0$ as $n\to+\infty$.
Taking $v=\varphi=u_n$ in \eqref{eq-energy-derivative},
we therefore have $A(u_n)=\int_{\R^5}f(u_n)u_n\dd x+o(1)$
as $n\to+\infty$.
Using Lemma~\ref{lem-positive-part-compact} and Fatou's lemma
for $f_2(u_n)u_n\ge0$, we then obtain from
\eqref{eq-nonlinearity-decomposition},
\eqref{eq-psp-integral-limits} and \eqref{eq-weak-limit-testing} that
\begin{align}
 5c
 &=\lim_{n\to+\infty}
 \left[\int_{\R^5}f_1(u_n)u_n\dd x
       -\int_{\R^5}f_2(u_n)u_n\dd x\right]\notag\\
 &\le\int_{\R^5}f_1(u)u\dd x
       -\int_{\R^5}f_2(u)u\dd x
 =A(u)\le\liminf_{n\to+\infty}A(u_n)=5c.
 \label{eq-gradient-recovery}
\end{align}
Since $\nabla u_n\rightharpoonup\nabla u$ in $L^2(\R^5)$
in view of \eqref{eq-psp-weak}, we deduce from
\eqref{eq-gradient-recovery} that
\begin{equation}\label{eq-gradient-strong}
 A(u)=5c>0,
 \ \ \nabla u_n\to\nabla u\,\ \ \text{in}\ \ L^2(\R^5)
 \ \ \text{as}\ \ n\to+\infty.
\end{equation}
In particular, $u\ne0$.

It then follows from \eqref{eq-positive-part-convergence}
and \eqref{eq-gradient-recovery} that
\begin{equation}\label{eq-negative-part-equality}
 \int_{\R^5}f_2(u_n)u_n\dd x\to
 \int_{\R^5}f_2(u)u\dd x
 \ \ \text{as}\ \ n\to+\infty.
\end{equation}
Define
\[
 K(s):=f_2(s)s-\mu s^2,
 \ \ s\in\R.
\]
It follows from \eqref{eq-decomposition-estimates} that
$K(s)\ge0$ for any $s\in\R$. Since $K$ is continuous, we deduce from
\eqref{eq-psp-weak} that $K(u_n(x))\to K(u(x))$ for almost every $x\in\R^5$
as $n\to+\infty$.
Applying Fatou's lemma to $K(u_n)$, we then deduce from
\eqref{eq-negative-part-equality} that
\[
 \mu\limsup_{n\to+\infty}\norm{u_n}_{L^2(\R^5)}^2
 \le\int_{\R^5}f_2(u)u\dd x-\int_{\R^5}K(u)\dd x
 =\mu\norm{u}_{L^2(\R^5)}^2.
\]
Since $u_n\rightharpoonup u$ in $L^2(\R^5)$, we conclude that
$u_n\to u$ in $L^2(\R^5)$ as $n\to+\infty$.
It then follows from \eqref{eq-gradient-strong} that
$\norm{u_n-u}_{H^1(\R^5)}\to0$ as $n\to+\infty$.
Finally, since $A$ and $B$ are continuous on $H^1(\R^5)$,
it follows from \eqref{eq-pohozaev-functional} that $P$ is continuous on $X$.
We thus deduce from \eqref{eq-psp-definition} that
\[
 I(u)=\lim_{n\to+\infty}I(u_n)=c,
 \ \ P(u)=\lim_{n\to+\infty}P(u_n)=0.
\]
This proves \eqref{eq-psp-conclusion}, which completes the proof of
Proposition~\ref{prop-psp}.
\end{proof}

\section{Proof of Theorem~\ref{thm-main}}
\label{sec-multiplicity}

The purpose of this section is to complete the proof of
Theorem~\ref{thm-main}. 
We apply Theorem~\ref{lem-ikoma} with
$E=X$, $\Phi=I|_X$ and $S_\theta=T_\theta|_X$.

It follows from Lemma~\ref{lem-scaling} that
$(T_\theta|_X)_{\theta\in\R}$ is a strongly continuous group
of bounded linear operators on $X$ and
$\widetilde I\in C^1(\R\times X,\R)$.
We also deduce from Proposition~\ref{prop-psp} that $I|_X$
satisfies $(\mathrm{PSP})_c$ for each $c>0$.
Since $I|_X$ is even and of class $C^1$, it remains to verify
the geometric conditions (i) and (ii) in Theorem~\ref{lem-ikoma}.
To obtain the maps $\gamma_k$ in condition (ii), we first
construct odd maps into $\{v\in X:\,B(v)>0\}$.

\begin{prop}\label{prop-positive-sets}
Let $X$ and $B$ be defined by \eqref{eq-symmetry-space}
and \eqref{eq-ab-energy}, respectively. Then for each integer $k\ge1$,
there exists a continuous odd map $\Lambda_k:S^{k-1}\to X$ such that
\begin{equation}\label{eq-positive-sphere}
 \inf_{\sigma\in S^{k-1}}B(\Lambda_k(\sigma))>0.
\end{equation}
\end{prop}

\begin{proof}
We first construct $k$ disjoint pairs of cones in $\R^5$.
For this purpose, define
\begin{equation}\label{eq-angular-invariant}
 d(x):=\frac{\det Z}{|x|^3},
 \ \ x\in\R^5\setminus\{0\},
\end{equation}
where $Z=\sum_{i=1}^5 x_iE_i$ for $x=(x_1,\ldots,x_5)$.
Thus $d\in C^\infty(\R^5\setminus\{0\})$.
Since $\det(RZR^\top)=\det Z$ for any $R\in\SO(3)$ and
$\det(sZ)=s^3\det Z$ for any $s\in\R$, we deduce from
\eqref{eq-matrix-action} and \eqref{eq-angular-invariant} that
for any $h\in H$, $t>0$ and $x\ne0$,
\begin{equation}\label{eq-angular-properties}
 d(hx)=d(x),\ \ d(\tau x)=-d(x),\ \ d(tx)=d(x).
\end{equation}
For $Z=\operatorname{diag}(2,-1,-1)$, we have $\det Z=2$.
It then follows from
\eqref{eq-angular-properties} that
\[
 a:=\max_{x\in S^4}d(x)>0,
 \ \ \min_{x\in S^4}d(x)=-a<0.
\]
Using the continuity of $d$ on the connected sphere $S^4$,
we then obtain that the interval $(0,a)\subset d(S^4)$.
Choose nonempty open intervals $I_1,\ldots,I_k$ such that
$\overline{I_j}\subset(0,a)$ for each $j$ and
$\overline{I_i}\cap\overline{I_j}=\varnothing$, $i\ne j$.
Define for each $j=1,\ldots,k$, 
\begin{equation}\label{eq-cone-domains}
 \mathcal C_j:=\{x\ne0:\,d(x)\in I_j\},
 \ \ \Omega_j:=\{x\in\mathcal C_j:\,1<|x|<2\}.
\end{equation}
Since $I_j\subset d(S^4)$, we may choose $x_j\in S^4$
such that $d(x_j)\in I_j$. For any $1<t<2$, we have
$|tx_j|=t$ and $d(tx_j)=d(x_j)\in I_j$, so that $tx_j\in\Omega_j$.
Thus $\Omega_j$ is nonempty, open and bounded, and hence
$0<|\Omega_j|<+\infty$.
We then deduce from \eqref{eq-angular-properties} that
\begin{equation}\label{eq-cone-properties}
 \begin{gathered}
 t(\mathcal C_j\cup\tau\mathcal C_j)=\mathcal C_j\cup\tau\mathcal C_j,
 \ \ t>0,\ \ 1\le j\le k,\\
 (\mathcal C_i\cup\tau\mathcal C_i)\cap
 (\mathcal C_j\cup\tau\mathcal C_j)=\varnothing,
 \ \ 1\le i<j\le k.
 \end{gathered}
\end{equation}

We now show that for each $j=1,\ldots,k$, there exists $v_j\in X$
such that $\supp v_j\subset\Omega_j\cup\tau\Omega_j$ and $B(v_j)>0$. 
Choose a sequence $(\eta_\ell)_{\ell\ge1}\subset C_c^\infty\bigl((1,2)\bigr)$
such that for any $r\in(1,2)$,
\[
 0\le\eta_\ell(r)\le1,\ \ \forall\,\ell\ge1;
 \ \ \eta_\ell(r)\to1\ \ \text{as}\ \ \ell\to+\infty.
\] 
For each $j=1,\ldots,k$, choose a sequence
$(\theta_{j,\ell})_{\ell\ge1}\subset C_c^\infty(I_j)$
such that for any $s\in I_j$,
\[
 0\le\theta_{j,\ell}(s)\le1,\ \ \forall\,\ell\ge1; 
 \ \ \theta_{j,\ell}(s)\to1\ \ \text{as}\ \ \ell\to+\infty.
\]
Extend $\eta_\ell$ and $\theta_{j,\ell}$ by zero outside $(1,2)$
and $I_j$, respectively. On the other hand,  the construction in the proof of Lemma~\ref{lem-truncation} implies that
there exists $a_0>0$ such that $G(a_0)>0$ and $f=g$ on $[0,a_0]$.
Taking $\zeta=a_0>0$, we obtain $F(\zeta)=G(a_0)>0$. For the above $\zeta>0$, we define
\[
 v_{j,\ell}(x):=
 \begin{cases}
  \zeta\eta_\ell(|x|)
  [\theta_{j,\ell}(d(x))-\theta_{j,\ell}(-d(x))], & x\ne0,\\
  0, & x=0.
 \end{cases}
\]
Then $v_{j,\ell}\in C_c^\infty(\R^5)$ and
$\supp v_{j,\ell}\subset\Omega_j\cup\tau\Omega_j$.
It follows from \eqref{eq-angular-properties} that $v_{j,\ell}\in X$.
For any $x\in\Omega_j$, it follows from \eqref{eq-cone-domains}
that $d(x)\in I_j\subset(0,a)$. We thus obtain that $\theta_{j,\ell}(-d(x))=0$ and
\[
 0\le v_{j,\ell}(x)
 =\zeta\eta_\ell(|x|)\theta_{j,\ell}(d(x))\le\zeta,
 \ \ v_{j,\ell}(x)\to\zeta
 \ \ \text{as}\ \ \ell\to+\infty.
\]
Since $F$ is even and $v_{j,\ell}(\tau x)=-v_{j,\ell}(x)$,
we have $B(v_{j,\ell})=2\int_{\Omega_j}F(v_{j,\ell})\dd x$.
Applying the dominated convergence theorem on $\Omega_j$, where
$|F(v_{j,\ell})|\le\max_{0\le s\le\zeta}|F(s)|$ and
$|\Omega_j|<+\infty$, we then obtain that
\[
 B(v_{j,\ell})\to2|\Omega_j|F(\zeta)>0
 \ \ \text{as}\ \ \ell\to+\infty.
\]
Since $k$ is finite, we may choose $\ell$ such that
$B(v_{j,\ell})>0$ for each $j=1,\ldots,k$ and set
$v_j:=v_{j,\ell}$.

Finally, we construct $\Lambda_k$ by dilating $v_1,\ldots,v_k$
independently.
Define for any $t\in\R$ and $x\in\R^5$,
\begin{equation}\label{eq-signed-dilation-definition}
 D_tv_j(x):=
 \begin{cases}
 \sgn(t)v_j(x/|t|),&t\ne0,\\
 0,&t=0.
 \end{cases}
\end{equation}
For $t\ne0$, the dilation changes the spatial scale but preserves
the absolute values of $v_j$, since
$|D_tv_j(|t|x)|=|v_j(x)|$.
We then obtain that
\begin{equation}\label{eq-signed-dilation}
 \begin{gathered}
  A(D_tv_j)=|t|^3A(v_j),\ \ B(D_tv_j)=|t|^5B(v_j),\\
  \norm{D_tv_j}_{L^2(\R^5)}^2=|t|^5\norm{v_j}_{L^2(\R^5)}^2,
  \ \ \forall\,t\in\R.
 \end{gathered}
\end{equation}
Since $D_tv_j=\sgn(t)T_{\log|t|}v_j$ for any $t\ne0$,
it follows from Lemma~\ref{lem-scaling} that $t\mapsto D_tv_j$
is continuous into $X$ on $\R\setminus\{0\}$.
We also deduce from \eqref{eq-signed-dilation} that
$\norm{D_tv_j-D_0v_j}_X\to0$ as $t\to0$. Thus the map
\[
 \Lambda_k(\sigma):=\sum_{j=1}^kD_{\sigma_j}v_j,
 \ \ \sigma\in S^{k-1},
\]
is continuous and odd. For any $\sigma\in S^{k-1}$, it follows from
\eqref{eq-cone-properties} and \eqref{eq-signed-dilation-definition} that
\begin{equation}\label{eq-dilated-supports}
 \begin{gathered}
  \supp(D_{\sigma_j}v_j)\subset\mathcal C_j\cup\tau\mathcal C_j,
  \ \ 1\le j\le k,\\
  \supp(D_{\sigma_i}v_i)\cap\supp(D_{\sigma_j}v_j)=\varnothing,
  \ \ 1\le i<j\le k.
 \end{gathered}
\end{equation}
We then deduce from \eqref{eq-signed-dilation} and
\eqref{eq-dilated-supports} that
\begin{equation}\label{eq-potential-sphere-bound}
 B(\Lambda_k(\sigma))
 =\sum_{j=1}^k B(D_{\sigma_j}v_j)
 =\sum_{j=1}^k|\sigma_j|^5B(v_j)>0,
 \ \ \forall\,\sigma\in S^{k-1}.
\end{equation}
Since $B\circ\Lambda_k$ is continuous on the compact sphere
$S^{k-1}$, $B\circ\Lambda_k$ attains its minimum at some $\sigma_0\in S^{k-1}$.
We then deduce from \eqref{eq-potential-sphere-bound} that
\[
 \inf_{\sigma\in S^{k-1}}B(\Lambda_k(\sigma))
 =B(\Lambda_k(\sigma_0))>0.
\]
This proves \eqref{eq-positive-sphere}, which completes the proof of
Proposition~\ref{prop-positive-sets}.
\end{proof}

We verify conditions (i) and (ii) of
Theorem~\ref{lem-ikoma} in the following lemma. 

\begin{lem}\label{lem-mountain-pass-geometry}
Let $X$ and $I$ be defined by \eqref{eq-symmetry-space} and
\eqref{eq-truncated-energy}, respectively.
Then there exist $r_0,\alpha_0>0$ such that
\begin{equation}\label{eq-small-sphere}
 I(0)=0,
 \ \ \inf_{\substack{u\in X\\\norm{u}_X=r_0}}I(u)
 \ge\alpha_0>0.
\end{equation}
Moreover, for each integer $k\ge1$, there exists a continuous odd
map $\gamma_k:S^{k-1}\to X$ such that
\begin{equation}\label{eq-negative-sphere}
 \inf_{\sigma\in S^{k-1}}
 \norm{\gamma_k(\sigma)}_X>r_0,
 \ \ \max_{\sigma\in S^{k-1}}I(\gamma_k(\sigma))<0.
\end{equation}
\end{lem}

\begin{proof}
Substituting $F=F_1-F_2$ in
$B(u)=\int_{\R^5}F(u)\dd x$ and applying
the Sobolev inequality, we then deduce from
\eqref{eq-decomposition-estimates} that there exist $c_1,c_2>0$
such that
\[
 \begin{aligned}
 I(u)
 &=\frac12A(u)+\int_{\R^5}F_2(u)\dd x
                 -\int_{\R^5}F_1(u)\dd x\\
 &\ge\frac12A(u)+\frac\mu2\norm{u}_{L^2(\R^5)}^2
                  -C\norm{u}_{L^{2^*}(\R^5)}^{2^*}\\
 &\ge c_1\norm{u}_X^2
       -c_2\norm{u}_X^{2^*},
 \ \ \forall\,u\in X.
 \end{aligned}
\]
Choose $r_0>0$ such that $c_2r_0^{2^*-2}\le c_1/2$.
Then for any $u\in X$ satisfying $\norm{u}_X\le r_0$, we have
\begin{equation}\label{eq-small-ball-bound}
 I(u)\ge\frac{c_1}{2}\norm{u}_X^2.
\end{equation}
Since $I(0)=0$, this proves \eqref{eq-small-sphere}
with $\alpha_0=c_1r_0^2/2$.

Fix an integer $k\ge1$ and let $\Lambda_k$ be the map as in
Proposition~\ref{prop-positive-sets}. It follows from
\eqref{eq-positive-sphere} that
\[
 b_k:=\min_{\sigma\in S^{k-1}}B(\Lambda_k(\sigma))>0.
\]
The continuous function $A\circ\Lambda_k$ has a finite maximum $M_k$ on $S^{k-1}$.
Choose $R_k>0$ such that
\begin{equation}\label{eq-Rk-choice}
 \tfrac12 M_k R_k^3-b_k R_k^5<0,
\end{equation}
and define $\gamma_k:S^{k-1}\to X$ by
\[
 \gamma_k(\sigma)(x):=\Lambda_k(\sigma)(x/R_k),
 \ \ \forall\,\sigma\in S^{k-1},\ \ x\in\R^5.
\]
It follows from Lemma~\ref{lem-scaling} that
$v\mapsto v(\cdot/R_k)$ is a bounded linear map on $X$.
Since $\Lambda_k:S^{k-1}\to X$ is continuous and odd,
we conclude that $\gamma_k$ is continuous and odd.
Changing variables $y=x/R_k$ in $A(\gamma_k(\sigma))$ and
$B(\gamma_k(\sigma))$, we then deduce from \eqref{eq-Rk-choice} that
for any $\sigma\in S^{k-1}$,
\[
 I(\gamma_k(\sigma))
 =\tfrac12 R_k^3 A(\Lambda_k(\sigma))-R_k^5 B(\Lambda_k(\sigma))
 \le\tfrac12 M_k R_k^3-b_k R_k^5<0.
\]
Since $I(\gamma_k(\sigma))<0$, we deduce from
\eqref{eq-small-ball-bound} that $\norm{\gamma_k(\sigma)}_X>r_0$
for any $\sigma\in S^{k-1}$. Since $\gamma_k$ is continuous
on the compact sphere $S^{k-1}$, the minimum of
$\norm{\gamma_k(\sigma)}_X$ is attained and is therefore
strictly greater than $r_0$.
This proves \eqref{eq-negative-sphere}, which completes the proof
of Lemma~\ref{lem-mountain-pass-geometry}.
\end{proof}

\begin{proof}[Proof of Theorem~\ref{thm-main}]
It follows from Theorem~\ref{lem-ikoma},
Proposition~\ref{prop-psp} and Lemma~\ref{lem-mountain-pass-geometry}
that there exists a sequence $(u_k)\subset X$ such that
\begin{equation}\label{eq-critical-energy}
 I'(u_k)|_X=0,\ \ P(u_k)=0,
 \ \ I(u_k)\to+\infty
 \ \ \text{as}\ \ k\to+\infty.
\end{equation}
Up to a subsequence, we may assume that
$0<I(u_k)<I(u_{k+1})$ for each $k\ge1$.
In particular, $u_k\ne0$ for each $k\ge1$.
Since $\mathcal P\varphi\in X$ for any $\varphi\in H^1(\R^5)$,
we deduce from \eqref{eq-residual-average} and \eqref{eq-critical-energy} that
\[
 I'(u_k)[\varphi]=I'(u_k)[\mathcal P\varphi]=0,
 \ \ \forall\,\varphi\in H^1(\R^5).
\]
It then follows from \eqref{eq-energy-derivative} that each $u_k$
is a weak solution of \eqref{eq-truncated}.

Since $\tau=-\operatorname{Id}_V$ and $u_k\in X$, it follows from
\eqref{eq-symmetry-space} that $u_k(-x)=-u_k(x)$
for almost every $x\in\R^5$.
This proves \eqref{eq-main-oddness}.
We also deduce from Lemma~\ref{lem-nonradial} that $u_k$ is
sign-changing and nonradial in $\R^5$.
It then follows from Lemma~\ref{lem-truncation} that $u_k$ is also
a weak solution of \eqref{mainequation} and satisfies
$G(u_k)=F(u_k)$ almost everywhere in $\R^5$.
By the Sobolev embedding
$H^1(\R^5)\hookrightarrow L^2(\R^5)\cap L^{2^*}(\R^5)$,
we deduce from \eqref{eq-global-growth} that $F(u_k)\in L^1(\R^5)$.
Thus $G(u_k)\in L^1(\R^5)$ and $J(u_k)=I(u_k)$.
Since $0<I(u_k)<I(u_{k+1})$ for each $k\ge1$, we conclude from
\eqref{eq-critical-energy} that \eqref{eq-main-energy-limit} holds.

Finally, since $G$ is even, we deduce from \eqref{eq-original-energy}
and \eqref{eq-geometric-equivalence} that geometrically equivalent
solutions have the same energy. It then follows from
\eqref{eq-main-energy-limit} that the weak solutions $u_k$ of
\eqref{mainequation} are pairwise geometrically inequivalent,
which completes the proof of Theorem~\ref{thm-main}.
\end{proof}

\section*{Statements and Declarations}
\noindent\textbf{Data Availability} Data sharing is not applicable to this article, as no datasets were generated or analyzed
during the current study.\\

\noindent\textbf{Conflict of interest}
The authors declare that they have no financial or proprietary interests in any material
discussed in this article. On behalf of all authors, the corresponding author states that there are no conflicts
of interest.\\

\noindent
\textbf{Declaration of generative AI and AI-assisted technologies in the writing process:} During the preparation of
this work, the authors used ChatGPT-6.1 Sol to assist with calculations, the review of mathematical arguments
and calculations, and language editing, including grammar and spelling corrections. After using this tool, the
authors reviewed and edited the content as needed and take full responsibility for the content of the published article.

\bibliographystyle{elsarticle-num-sort}

\begin{thebibliography}{99}

{\bibitem{AoMussoPacardWei2016}
W.~W. Ao, M.~Musso, F.~Pacard, and J.~C. Wei, {\em Solutions without
any symmetry for semilinear elliptic problems}, J. Funct. Anal.
{\bfseries 270}~(\mbox{3}) (2016), 884--956.
\par}

{\bibitem{AoMussoWei2019}
W.~W. Ao, M.~Musso, and J.~C. Wei, {\em Nondegeneracy of nonradial
sign-changing solutions to the nonlinear {Schr\"odinger} equation},
Bull. Soc. Math. France {\bfseries 147}~(\mbox{1}) (2019), 1--48.
\par}

\bibitem{BartschWillem1993}
T.~Bartsch and M.~Willem, {\em Infinitely many nonradial solutions of a
  {Euclidean} scalar field equation}, J. Funct. Anal. {\bfseries
  117}~(\mbox{2}) (1993), 447--460.

\bibitem{BerestyckiLions1983I}
H.~Berestycki and P.-L. Lions, {\em Nonlinear scalar field equations, {I}.
  {Existence} of a ground state}, Arch. Ration. Mech. Anal. {\bfseries
  82}~(\mbox{4}) (1983), 313--345.

\bibitem{BerestyckiLions1983II}
H.~Berestycki and P.-L. Lions, {\em Nonlinear scalar field equations, {II}.
  {Existence} of infinitely many solutions}, Arch. Ration. Mech. Anal.
  {\bfseries 82}~(\mbox{4}) (1983), 347--375.

{\bibitem{BieganowskiStrzelecki2026}
B.~Bieganowski and D.~Strzelecki, {\em Note on the multiplicity of
solutions for nonlinear scalar field equations with a critical
inverse-square potential}, Anal. Math. Phys. {\bfseries 16}~(\mbox{3}) (2026), 69.
\par}

\bibitem{BiliottiSiciliano2021}
L.~Biliotti and G.~Siciliano, {\em A group theoretic proof of a compactness
  lemma and existence of nonradial solutions for semilinear elliptic
  equations}, Ann. Mat. Pura Appl. {\bfseries 200}~(\mbox{2}) (2021), 845--865.

{\bibitem{ClappSoares2023}
M.~Clapp and M.~Soares, {\em Energy estimates for seminodal solutions
to an elliptic system with mixed couplings}, NoDEA Nonlinear
Differential Equations Appl. {\bfseries 30}~(\mbox{1}) (2023), 11.
\par}

\bibitem{HirataIkomaTanaka2010}
J.~Hirata, N.~Ikoma, and K.~Tanaka, {\em Nonlinear scalar field equations in
  {$\mathbb R^N$}: Mountain pass and symmetric mountain pass approaches},
  Topol. Methods Nonlinear Anal. {\bfseries 35}~(\mbox{2}) (2010), 253--276.

\bibitem{Ikoma2020}
N.~Ikoma, {\em Multiplicity of radial and nonradial solutions to equations
  with fractional operators}, Commun. Pure Appl. Anal. {\bfseries
  19}~(\mbox{7}) (2020), 3501--3530.

\bibitem{JeanjeanLu2020}
L.~Jeanjean and S.~S. Lu, {\em Nonlinear scalar field equations with general
  nonlinearity}, Nonlinear Anal. {\bfseries 190} (2020), 111604.

\bibitem{JeanjeanTanaka2003}
L.~Jeanjean and K.~Tanaka, {\em A remark on least energy solutions in {$\mathbb
  R^N$}}, Proc. Amer. Math. Soc. {\bfseries 131}~(\mbox{8}) (2003), 2399--2408.

\bibitem{LiuKangTang2024}
X.~Q. Liu, J.~C. Kang, and C.~L. Tang, {\em Remarks on the {Berestycki--Lions}
  conditions for the existence of solutions}, Front. Math. {\bfseries
  19}~(\mbox{4}) (2024), 599--608.

\bibitem{LorcaUbilla2004}
S.~Lorca and P.~Ubilla, {\em Symmetric and nonsymmetric solutions for an
  elliptic equation on {$\mathbb R^N$}}, Nonlinear Anal. {\bfseries
  58}~(\mbox{7--8}) (2004), 961--968.

{\bibitem{LuLiu2026}
Q.~P. Lu and S.~L. Liu, {\em Radial and nonradial solutions for nonlinear
scalar field equations and a new proof for certain {Gagliardo-Nirenberg}
type inequality on the plane}, preprint, arXiv:2611.02524, 2026.
\par}

\bibitem{Marzantowicz2019}
W.~Marzantowicz, {\em Geometrically distinct solutions given by symmetries of
  variational problems with the {$O(N)$}-symmetry}, Commun. Contemp. Math.
  {\bfseries 21}~(\mbox{8}) (2019), 1850080.

\bibitem{Mederski2020}
J.~Mederski, {\em Nonradial solutions of nonlinear scalar field equations},
  Nonlinearity {\bfseries 33}~(\mbox{12}) (2020), 6349--6380.

{\bibitem{Mederski2021}
J.~Mederski, {\em General class of optimal {Sobolev} inequalities and
nonlinear scalar field equations}, J. Differential Equations
{\bfseries 281} (2021), 411--441.
\par}

\bibitem{MussoPacardWei2012}
M.~Musso, F.~Pacard, and J.~C. Wei, {\em Finite-energy sign-changing solutions
  with dihedral symmetry for the stationary nonlinear {Schr\"odinger}
  equation}, J. Eur. Math. Soc. {\bfseries 14}~(\mbox{6}) (2012), 1923--1953.

\bibitem{Palais1979}
R.~S. Palais, {\em The principle of symmetric criticality}, Comm. Math. Phys.
  {\bfseries 69}~(\mbox{1}) (1979), 19--30.

\bibitem{Strauss1977}
W.~A. Strauss, {\em Existence of solitary waves in higher dimensions}, Comm.
  Math. Phys. {\bfseries 55}~(\mbox{2}) (1977), 149--162.

\bibitem{Willem1996}
M.~Willem, {\em Minimax Theorems}, Progress in Nonlinear Differential Equations
  and Their Applications, vol.~24, Birkh\"auser Boston, Boston, MA, 1996.

\bibitem{ZhuYang2026}
H.~Q. Zhu and X.~Y. Yang, {\em Multiple non-spherically symmetric solutions for
  a nonlinear {Schr\"odinger} equation}, Bound. Value Probl. {\bfseries 2026}~(\mbox{1})
  (2026), 47.

\end{thebibliography}

\end{document}